%% file: main.tex
\pdfoutput=1
\documentclass[11pt]{article}
\usepackage[T1]{fontenc}
\usepackage{lmodern,microtype}
\usepackage[margin=1in]{geometry}
\usepackage{amsmath,amssymb,amsthm,booktabs,array}
\usepackage{xcolor,tikz}
\usepackage[colorlinks=true,linkcolor=blue!45!black,citecolor=blue!45!black,urlcolor=blue!45!black]{hyperref}
\hypersetup{pdftitle={Counting Boolean threshold functions through eleven variables},pdfauthor={Vardan Grigoryants}}
\newtheorem{theorem}{Theorem}
\newtheorem{lemma}[theorem]{Lemma}
\newcommand{\F}{\mathbb F}
\newcommand{\T}{\mathcal T}
\newcommand{\V}{\{0,1\}}
\newcommand{\R}{\mathbb R}
\newcommand{\Z}{\mathbb Z}
\input{tex/historical-numbers}
\title{Counting Boolean threshold functions through eleven variables}
\author{Vardan Grigoryants\\[3pt]\small Yerevan, Armenia\\\small\href{mailto:grig.var@gmail.com}{\texttt{grig.var@gmail.com}}}
\date{}
\begin{document}
\maketitle

\begin{abstract}
There are $626{,}073{,}967{,}870{,}080{,}286{,}005{,}233{,}336$ Boolean
threshold functions on eleven labelled inputs. I first computed the ten-input
count by interpolating the characteristic polynomial of the threshold
arrangement from finite-field evaluations. Each ten-input evaluation is a
second moment of the number of residues missed by subset sums of nine weights.
I then developed a geometric method to reach eleven inputs. It averages
the M\"obius recurrence over flags of flats and groups basis matrices by
their signed column supports. Applied at ten inputs, it recovers the same
characteristic polynomial. Both methods give
$4{,}728{,}660{,}917{,}276{,}019{,}846{,}718$ chambers at ten inputs.
A third method, Gowda's earlier cofactor recursion, gives the same count.
The two polynomial computations agree in all 75 coefficient positions for
one through ten inputs. After monicity, centrality and the supplied leading
coefficients, the finite-field interpolations determine 49 parameters.
\end{abstract}

\section{Counting choices of a hyperplane}
How many different truth tables can a single linear inequality realize on the
vertices of a cube? Oriented lines realize fourteen of the sixteen labellings of
a square. The two alternating labellings fail because their positive and
negative diagonals intersect. In higher dimensions, listing even the
successful truth tables soon becomes prohibitive. We count the sign patterns
of affine functions that are nonzero at every vertex.

Write $T(n)$ for the number of functions $f:\V^n\to\V$ of the form
$f(x)=\mathbf 1[\theta+w\cdot x>0]$. The coordinates are labelled, and both
constant functions and functions with irrelevant coordinates are included.
Because the cube is finite, decreasing the bias slightly makes every negative
example strictly negative while preserving all positive scores. In parameter
space each input $x$ defines a wall
\[
 H_x=\{(\theta,w)\in\R^{n+1}:\theta+w\cdot x=0\}.
\]
A strictly realized truth table gives an intersection of open half-spaces.
It is convex, and the sign at every vertex is constant on a chamber.
Hence the truth tables are in bijection with the chambers of the central arrangement
$\T_n=\{H_x:x\in\V^n\}$. The arrangement has full rank $n+1$ since the
normals $(1,0)$ and $(1,e_i)$ span. Write its characteristic polynomial as
$\chi_n(t)=\sum_{j=0}^{n+1}(-1)^j b_j(n)t^{n+1-j}$, where the $b_j$ are
the unsigned Whitney numbers of the first kind. Zaslavsky's theorem gives
$T(n)=(-1)^{n+1}\chi_n(-1)=\sum_j b_j(n)$ \cite{zaslavsky}.

\begin{theorem}\label{thm:main}
The characteristic polynomials for the arrangements on nine, ten and
eleven inputs have the coefficients in Table~\ref{tab:whitney}.
In particular,
\[
             T(10)=\CountTen,\qquad
             T(11)=626{,}073{,}967{,}870{,}080{,}286{,}005{,}233{,}336.
\]
\end{theorem}

Muroga, Toda and Kondo enumerated the functions through six inputs
\cite{muroga62}. Winder treated seven inputs \cite{winder65}, Muroga,
Tsuboi and Baugh eight \cite{mtb70}, and Gruzling nine \cite{gruzling}.
The inclusive seven-input total used here is the entry for all functions
in \cite[Table~I]{mtb70}. Brysiewicz, Eble and
K\"uhne computed the full arrangement polynomials through eight inputs and
gave formulas for the first Whitney numbers \cite[\S6.2, Remark~6.2 and Table~3]{bek}. Gowda
reported $T(10)=\CountTen$ by cofactor recursion, together with
$1{,}435{,}237{,}331{,}612$ canonical functions and feasibility certificates
\cite{gowda}.

Sections~\ref{sec:field-moments}--\ref{sec:reconstruction} count weights
and biases that avoid all walls over good finite fields. These integer
complement sizes determine $\chi_n$ by interpolation over $\mathbb Q$.
The evaluation $(-1)^{n+1}\chi_n(-1)$ gives the first column of counts in
Table~\ref{tab:cross-dimensions}. This is how I first obtained $T(10)$.
To reach $T(11)$ I used the geometric enumeration of
Sections~\ref{sec:cube-flags}--\ref{sec:geometric-checks}.
Starting from signed bases, I enumerated covers in quotients and summed the resulting
M\"obius weights by rank. Their sum gives the second column. At ten inputs
the two calculations agree on all twelve coefficients of $\chi_{10}$.
Gowda's cofactor count independently checks the resulting chamber count
$T(10)=-\chi_{10}(-1)$.
For $1\le n\le8$ the field calculation fits $1+\cdots+8=36$ parameters and
checks eight additional field values. For $n=9,10$ it uses the same leading
formulas through rank three and fits six and seven parameters, respectively,
from the first and second moments of the same nine-weight enumeration. One
additional first moment checks the nine-input fit. The geometric calculation
obtains ranks two and three from signed supports and uses centrality to
recover rank six whenever it occurs. Each method constructs its own
coefficient vectors before the comparison.

\input{tex/results}
\input{tex/finite}
\input{tex/geometry}
\input{tex/assurance}
\input{tex/records}

\input{tex/references}
\end{document}

%% file: tex/historical-numbers.tex
\newcommand{\CountTen}{4{,}728{,}660{,}917{,}276{,}019{,}846{,}718}

\newcommand{\FieldTable}{%
\small\begin{tabular}{rrrr}\toprule
$p$ & Parts & $\chi_9(p)$ & $\chi_{10}(p)$ \\ \midrule
$269$ & 429 & $317{,}533{,}857{,}032{,}783{,}672{,}349{,}968$ & $18{,}500{,}689{,}999{,}908{,}120{,}195{,}327{,}932$ \\
$277$ & 488 & $446{,}902{,}264{,}216{,}434{,}552{,}956{,}304$ & $27{,}503{,}972{,}001{,}557{,}896{,}511{,}519{,}172$ \\
$281$ & 524 & $528{,}030{,}190{,}307{,}019{,}021{,}755{,}840$ & $33{,}385{,}379{,}028{,}089{,}547{,}930{,}264{,}920$ \\
$293$ & 639 & $857{,}722{,}028{,}310{,}323{,}349{,}005{,}840$ & $58{,}704{,}445{,}052{,}597{,}468{,}430{,}433{,}364$ \\
$307$ & 816 & $1{,}470{,}344{,}630{,}067{,}392{,}231{,}362{,}644$ & $110{,}038{,}483{,}991{,}624{,}839{,}107{,}332{,}742$ \\
$311$ & 878 & $1{,}706{,}617{,}474{,}171{,}601{,}985{,}075{,}380$ & $130{,}941{,}942{,}252{,}295{,}224{,}935{,}429{,}690$ \\
$313$ & 912 & $1{,}837{,}176{,}580{,}529{,}451{,}831{,}883{,}200$ & $142{,}711{,}013{,}107{,}558{,}408{,}942{,}558{,}584$ \\
\bottomrule\end{tabular}}

%% file: tex/results.tex
% Generated by replay/verify.py from the two computation routes.
\begin{table}[htbp]\centering
\caption{Numbers of threshold functions on labelled inputs. The finite-field column ends at ten inputs.}\label{tab:cross-dimensions}
\small\begin{tabular}{r@{\quad}r@{\quad}r}\toprule
$n$ & Finite fields & Flat enumeration \\ \midrule
1 & $4$ & $4$ \\
2 & $14$ & $14$ \\
3 & $104$ & $104$ \\
4 & $1{,}882$ & $1{,}882$ \\
5 & $94{,}572$ & $94{,}572$ \\
6 & $15{,}028{,}134$ & $15{,}028{,}134$ \\
7 & $8{,}378{,}070{,}864$ & $8{,}378{,}070{,}864$ \\
8 & $17{,}561{,}539{,}552{,}946$ & $17{,}561{,}539{,}552{,}946$ \\
9 & $144{,}130{,}531{,}453{,}121{,}108$ & $144{,}130{,}531{,}453{,}121{,}108$ \\
10 & $4{,}728{,}660{,}917{,}276{,}019{,}846{,}718$ & $4{,}728{,}660{,}917{,}276{,}019{,}846{,}718$ \\
11 & --- & $626{,}073{,}967{,}870{,}080{,}286{,}005{,}233{,}336$ \\
\bottomrule\end{tabular}\end{table}
\begin{table}[htbp]\centering
\caption{Unsigned Whitney numbers. Entry $b_i(n)$ contributes $(-1)^i b_i(n) q^{n+1-i}$ to the characteristic polynomial.}\label{tab:whitney}
\small\setlength{\tabcolsep}{3pt}\begin{tabular}{r r r r}\toprule
$i$ & $b_i(9)$ & $b_i(10)$ & $b_i(11)$ \\ \midrule
0 & $1$ & $1$ & $1$ \\
1 & $512$ & $1{,}024$ & $2{,}048$ \\
2 & $130{,}816$ & $523{,}776$ & $2{,}096{,}128$ \\
3 & $21{,}044{,}480$ & $171{,}136{,}768$ & $1{,}385{,}257{,}984$ \\
4 & $2{,}304{,}816{,}320$ & $38{,}969{,}708{,}800$ & $649{,}363{,}610{,}368$ \\
5 & $176{,}275{,}000{,}608$ & $6{,}404{,}991{,}010{,}176$ & $225{,}170{,}772{,}237{,}312$ \\
6 & $9{,}352{,}257{,}688{,}368$ & $765{,}177{,}670{,}746{,}720$ & $58{,}681{,}849{,}419{,}469{,}056$ \\
7 & $330{,}790{,}386{,}741{,}440$ & $65{,}376{,}759{,}556{,}933{,}264$ & $11{,}462{,}789{,}731{,}403{,}804{,}288$ \\
8 & $7{,}088{,}857{,}557{,}565{,}160$ & $3{,}816{,}612{,}525{,}134{,}717{,}440$ & $1{,}642{,}254{,}316{,}195{,}301{,}881{,}424$ \\
9 & $71{,}734{,}299{,}043{,}773{,}514$ & $137{,}634{,}575{,}372{,}482{,}533{,}356$ & $164{,}279{,}836{,}590{,}797{,}235{,}965{,}272$ \\
10 & $64{,}967{,}053{,}606{,}359{,}889$ & $2{,}360{,}513{,}080{,}896{,}234{,}226{,}622$ & $10{,}340{,}150{,}092{,}128{,}221{,}984{,}408{,}548$ \\
11 & --- & $2{,}226{,}630{,}500{,}100{,}808{,}308{,}771$ & $312{,}872{,}692{,}635{,}434{,}442{,}205{,}349{,}764$ \\
12 & --- & --- & $302{,}695{,}191{,}529{,}913{,}226{,}931{,}151{,}143$ \\
\bottomrule\end{tabular}\end{table}

%% file: tex/finite.tex
\section{Good reduction and a moment identity}\label{sec:field-moments}
For a prime $p$, write $\Sigma_p(w)=\{w\cdot x:x\in\V^n\}\subseteq\F_p$
for the subset sums of $w\in\F_p^n$. A prime is good for $\T_n$ if reduction
of the normals modulo $p$ preserves their matroid, that is, the ranks of all
subsets of normals. At such a prime the finite-field method gives
\begin{equation}\label{eq:finite}
 \chi_n(p)=\sum_{w\in\F_p^n}\bigl(p-|\Sigma_p(w)|\bigr).
\end{equation}
Indeed, rank preservation makes the inclusion--exclusion formula for the
complement over $\F_p$ equal to the characteristic polynomial evaluated at
$p$. A subset of walls of rank $r$ has $p^{n+1-r}$ common points.
This is the finite-field method \cite[Theorem~2.2]{athanasiadis}, related to
the critical theorem of Crapo and Rota \cite{craporota}. For each $w$ its admissible biases are
precisely those outside $-\Sigma_p(w)$.

\begin{lemma}\label{lem:primes}
Each of $269,277,281,293,307,311,313$ is good for $\T_{10}$ and $\T_9$.
\end{lemma}
\begin{proof}
For a full basis of homogenized cube vertices $(1,x_0),\ldots,(1,x_n)$,
replace coordinate column $j$ by the first column minus column $j$ whenever
$(x_0)_j=1$. This operation preserves the absolute determinant and sends
$x_0$ to zero. Subtracting the first row from all the others now identifies
the absolute determinant with that of a binary $n\times n$ matrix. For
$n<10$ adjoin an identity block to obtain a binary matrix of order ten with
the same determinant.
Normalizing the first row and column of an order-eleven sign matrix and
subtracting the first row shows that its absolute determinant divided by
$2^{10}$ ranges over precisely the absolute order-ten binary determinants.
Orrick's classification \cite[preprint, \S6, Table~2]{orrick05} gives maximum $320$
and omits each of the seven primes in the statement. Since twice the smallest
prime is greater than $320$, none divides a nonzero basis determinant.
Every rationally independent set extends to a full basis. Every rationally
dependent set has all its full-row-rank minors equal to zero over the
integers and hence after reduction. These two observations prove the claim.
\end{proof}

For a tuple $w$ of any length let $C(w)=\F_p\setminus\Sigma_p(w)$ and $D(w)=|C(w)|$.
Adjoining a tenth weight $v$ adds the translate $\Sigma_p(w)+v$ to the
set of old sums, so $C(w,v)=C(w)\cap(C(w)+v)$. Each ordered pair of elements
of $C(w)$ contributes once, at their difference. Therefore
\[
 \sum_{v\in\F_p}|C(w)\cap(C(w)+v)|=D(w)^2.
\]
Together with \eqref{eq:finite}, this gives three integer sums over
$w\in\F_p^9$ at each good prime,
\begin{equation}\label{eq:moments}
 \sum_w 1=p^9,\qquad \sum_w D(w)=\chi_9(p),\qquad
 \sum_w D(w)^2=\chi_{10}(p).
\end{equation}
For example, take one weight $1$ modulo 5. Its missing set is
$C=\{2,3,4\}$. As the next weight takes the values $0,1,2,3,4$, the
overlap sizes are $3,2,1,1,2$. Their sum is nine, the number of ordered
pairs of missing residues. This example illustrates the step used at nine
weights. For a given prefix only the size of $C$ is needed for both moments.
For two inputs, the zero first weight misses $p-1$ residues and each of the
$p-1$ nonzero first weights misses $p-2$. Thus at every good prime
\[
 \chi_2(p)=(p-1)^2+(p-1)(p-2)^2=p^3-4p^2+6p-3.
\]
The same polynomial follows from the geometric calculation for two inputs
in Section~\ref{sec:cube-flags}. Zaslavsky's formula gives fourteen chambers.

\begin{figure}[htbp]\centering
\begin{tikzpicture}[scale=.75]
\foreach \j in {0,...,4}{
 \coordinate (a\j) at ({90-72*\j}:1.2);
 \draw (0,0) ++({90-72*\j}:1.2) ++({90-72*\j}:.48) node {$\j$};
}
\draw[gray] (0,0) circle[radius=1.2];
\foreach \j in {0,1} {\draw[fill=white] (a\j) circle (.095);}
\foreach \j in {2,3,4} {\fill (a\j) circle (.095);}
\end{tikzpicture}
\caption{Missing subset sums for the weight $1$ modulo $5$ are filled.
An ordered pair of filled points determines a translation.}\label{fig:circle}
\end{figure}
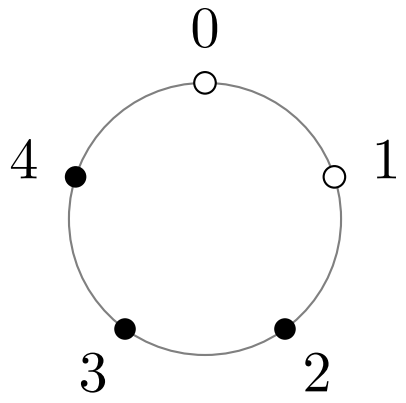

\section{Enumerating unsigned supports}
Permuting the weights preserves $D$. Negating one weight translates its subset
sums, and common nonzero scaling permutes the residues. To exploit these
symmetries put $H=(p-1)/2$ and identify $\F_p^\times/\{\pm1\}$ with the
additive cyclic group $\Z/H\Z$ by choosing a generator. The occupied classes
form a subset $S$ of size $s\le9$. Each class has multiplicity $c_i\ge1$ and
$r=\sum_i c_i\le9$. There are $9-r$ zero coordinates.

For $s\ge2$, list $S$ in cyclic order, root it at a class immediately
preceding a smallest positive gap and scale that class to index zero.
Write $g_1,\ldots,g_s$ for the successive gaps, including the closing gap,
and $k=|\{i:g_i=g_1\}|$. Thus $\sum_i g_i=H$. For each resulting rooted
word of gaps and multiplicities assign weight
\begin{equation}\label{eq:weight}
 H\frac{L}{k}\;\frac{9!}{(9-r)!\prod_{i=1}^s c_i!}\,2^r,
 \qquad L=\operatorname{lcm}(1,\ldots,9)=2520 .
\end{equation}
To see this, suppose the decorated support has a stabilizer of size $t$ under
cyclic translation. Translation acts freely on its positions. Its $k$ possible
roots give $k/t$ distinct anchored words, and its orbit consists of $H/t$
decorated supports. Summing $HL/k$ over these words gives $L H/t$.
The remaining factors in \eqref{eq:weight} choose the ordered coordinates
and their signs. This counts each labelled vector with scale $L$, including
supports with rotational symmetry.

For $s=0$ the sole vector has weight $L$ and $D=p-1$. For $s=1$ and each
$r=1,\ldots,9$, the weight is $LH\binom9r2^r$ and $D=p-1-r$ at the primes
used here. For larger supports the program builds a bit vector for $C$. Adding
a copy of a nonzero weight $v$ replaces it by $C\cap(C+v)$. Any nonempty
proper $C\subset\F_p$ loses at least one element under this operation,
since $C=C+v$ and $v\ne0$ would force $C=\F_p$. Thus a
branch with at most as many missing residues as remaining nonzero weights
has final deficiency zero and contributes nothing to either positive moment.

The program partitions the gap words by $s$, their minimum gap, and half-open
intervals for the second and third gaps when needed. Within each part it
enumerates all positive multiplicities and accumulates the two positive
moments with \eqref{eq:weight}. Separately, a dynamic program counts all
admissible gap words in the same part by partial gap sum and number of
minimum gaps. This includes the zero-deficiency branches. At each $s$ its
total scaled mass must be
\begin{equation}\label{eq:mass}
 L\binom Hs\sum_{j=0}^{s}(-1)^{s-j}\binom sj(2j+1)^9.
\end{equation}
Indeed, choose the $s$ unsigned classes and use inclusion--exclusion to
require that each occurs among the nine labelled entries, which may also be
zero. The sum over $s$ is $Lp^9$.

The per-part moment totals use unsigned 128-bit integers. Even the full scaled
second moment is at most $2520\cdot313^9\cdot312^2<2^{103}$. The inner
64-bit leaf sums are bounded by $156\cdot2520\cdot312^2$. For a fixed partial sum $u\le156$ and length $1\le j\le9$, at most
$\binom{u-1}{j-1}\le\binom{155}{8}$ positive gap sequences enter a cell
of the mass computation. The initial empty sequence contributes once. The isolated gap counter
fits in 64 bits, as does the number of signed assignments for a fixed
support, which is at most $19^9$. In the leaf accumulator the label multiplicity
has yet to be applied. The update first widens the multiplicity to unsigned
128 bits, then multiplies by $H$ and by the leaf sum. The mass update
likewise widens the gap counter before multiplying by $H$, the number of
signed assignments and $L/k$. The full scaled mass is $Lp^9$, which bounds
each nonnegative mass subtotal. These bounds refer to the seven production
fields.

\section{Reconstruction}\label{sec:reconstruction}
Since the arrangement is central and nonempty, $\chi_n(1)=0$. Write
$A_n(t)=\chi_n(t)/(t-1)=\sum_{j=0}^n a_jt^{n-j}$ with signed coefficients.
Comparing coefficients gives $a_0=1$ and $a_j=a_{j-1}+(-1)^j b_j(n)$ for $1\le j\le n$.
At nine and ten inputs the published prefix is \cite[Remark~6.2]{bek}
\begin{align*}
 b_0(n)&=1,\qquad b_1(n)=2^n,\qquad b_2(n)=(4^n-2^n)/2,\\
 b_3(n)&=(4\cdot8^n-3\cdot6^n-6\cdot4^n+5\cdot2^n)/24.
\end{align*}
Set $P_n(t)=\sum_{j=0}^3a_jt^{n-j}$ and $R_n=A_n-P_n$.
For example,
$P_{10}(t)=t^{10}-1023t^9+522753t^8-170614015t^7$.
The degree bounds are $\deg R_{10}\le6$ and $\deg R_9\le5$. At each measured prime,
\begin{equation}\label{eq:residual}
 y_{n,p}=\frac{\chi_n(p)}{p-1}-P_n(p)=R_n(p).
\end{equation}
The division by $p-1$ is exact. Take $E$ to be all seven evaluation points for $n=10$ and the first six
in increasing order for $n=9$. Lagrange interpolation gives
\begin{equation}\label{eq:interp}
 \chi_n(t)=(t-1)\left(P_n(t)+
   \sum_{p\in E}y_{n,p}\prod_{q\in E\setminus\{p\}}\frac{t-q}{p-q}\right).
\end{equation}
Uniqueness follows because the difference of two candidate residuals has
more distinct roots than its degree bound. Equation~\eqref{eq:interp} uses rational arithmetic on the integer field
counts $\chi_n(p)$.

\begin{table}[htbp]\centering
\caption{Finite-field complement sizes obtained by dividing the two positive
moments by the symmetry scale $2520$. A part is one disjoint domain of the
gap enumeration.}\label{tab:fields}\medskip
\FieldTable
\end{table}

For one through eight inputs I use only monicity and the central
root. Subtract the leading term $t^n$ from $\chi_n(t)/(t-1)$. The
remainder has degree at most $n-1$, so $n$ good fields determine it and
one more tests its prediction. For these smaller arrangements the supplement
selects odd primes with $(2^np)^2>(n+1)^{n+1}$. Indeed, a full basis
determinant is the determinant of an order-$(n+1)$ sign matrix divided in
absolute value by $2^n$. Hadamard's inequality then bounds each nonzero
basis determinant strictly below $p$. There are 36 interpolation values and eight held-out values over
the eight dimensions. The seven-field calculation uses the first six
first moments for $n=9$, with the seventh held out, and all seven second
moments for $n=10$. These evaluations give the finite-field column of
Table~\ref{tab:cross-dimensions}. The separate four-field reconstruction
in the historical records used additional low-rank information. Its
predictions at 307, 311 and 313 agree with the subsequent measurements.

%% file: tex/geometry.tex
\section{Counting by chains of cube flats}\label{sec:cube-flags}

Write \(d=n+1\) and \(N=2^n\). The invertible linear map
\((a,x)\mapsto(a,2x-a\mathbf{1})\) identifies the rays of the cube
normals \((1,x)\) with the projective sign vectors
\[
 P_d=\{-1,1\}^d/\{v\sim -v\}.
\]
A \emph{flat} \(H\) is the set of all points of \(P_d\) in the linear
span of a subset. Its rank is the dimension of this span. Write \(|H|\)
for its number of points and \(m(H)=|\mu(\varnothing,H)|\) for its
unsigned M\"obius weight in the lattice of flats. Then
\(b_j(n)=\sum_{\operatorname{rk}H=j}m(H)\). If
\(G\subset H\) and their ranks differ by one, write \(G\lessdot H\).

\subsection{Why an average counts a flat with its correct weight}

Fix a point \(e\in H\). Weisner's identity in the interval
\([\varnothing,H]\) gives a zero sum over the flats whose join with \(e\)
is \(H\) \cite[p.~351, Weisner's corollary]{rota}.
The terms with join \(H\) are \(H\) itself and the flats
\(G\lessdot H\) missing \(e\), since adjoining one point raises rank by
at most one. The alternating signs of the M\"obius function give
\[
 m(H)=\sum_{G\lessdot H,\ e\notin G}m(G).
\]
Choose any nonempty set \(E(H)\subseteq H\) and average this equality
over \(e\in E(H)\). It follows that
\begin{equation}\label{eq:weisner-share}
 m(H)=\sum_{G\lessdot H}m(G)\,a(G,H),\qquad
 a(G,H)=\frac{|E(H)\setminus G|}{|E(H)|}.
\end{equation}
The rule choosing \(E(H)\) must give the same set whichever \(G\) led to \(H\).

Consider two inputs. The four points of \(P_3\) have every triple
independent. The six rank-two flats are the six pairs, each of weight
one. With all four points distinguished at the top, each pair misses
two, and hence contributes \(1/2\). The top weight is three. Thus
\(\chi_2(q)=q^3-4q^2+6q-3\) and there are fourteen chambers.
The same argument applies when a flat has many thousands of ways of
being reached. One must sum the appropriate fraction for each way.

\subsection{Starting the sum at rank seven}

For \(k\ge1\), an ordered, oriented basis of \(k\) normals is a sign matrix with \(k\)
rows and \(d\) labelled columns. Up to sign, its distinct columns form
a support \(S\subseteq P_k\). For a spanning \(S\), retain one column of
each type in any order. Choose \(k\) independent columns and assign them
an arbitrary sign vector up to simultaneous reversal. These choices
specify a unique linear combination of the matrix rows. Keep it when
its value on every other column is \(1\) or \(-1\).
The surviving points, expressed in the pivot coordinates, form a
restriction \(F(S)\) of \(P_k\). Restriction to the pivots is injective
on the row span. This proves that \(F(S)\) contains exactly the points
in the flat spanned by the rows and preserves their dependencies.
Repeated columns or changes of column signs preserve this restriction.

Let \(\beta(F)\) count unordered bases. A specified support of size \(s\)
can be assigned to the labelled columns in
\(s!\left\{\begin{smallmatrix}d\\s\end{smallmatrix}\right\}\) ways,
where the braces denote a Stirling number of the second kind. Each
column then has two orientations. Each flat occurs with
\(2^k k!\,\beta(F)\) oriented, ordered row bases. Double counting gives
\begin{equation}\label{eq:sign-supports}
 b_k(n)=\frac{2^d}{2^k k!}
 \sum_{s=k}^{\min(d,2^{k-1})}
 s!\left\{\begin{matrix}d\\s\end{matrix}\right\}
 \sum_{\substack{S\subseteq P_k,\ |S|=s\\\operatorname{rk}S=k}}
 \frac{m(F(S))}{\beta(F(S))}.
\end{equation}
An empty sum gives zero when \(k>d\). This is a finite small-rank
formula as well as the starting point for the higher ranks. For example,
at rank five the inner supports come from just sixteen points. To
evaluate their local weights directly, order the points of \(F\) and
count its bases and its bases containing no broken circuit. The
broken-circuit theorem identifies the latter count with \(m(F)\) \cite[Prop.~7.4.5]{bjorner}.
Equivalently, the spanning-subset expansion gives
\[
 m(F)=\sum_{\substack{A\subseteq F\\\operatorname{rk}A=k}}
               (-1)^{|A|-k}.
\]
The supplement also gives the low-rank column formulas and their
rational coefficient checks. For the eleven-input chamber count, centrality
allows us to use just the odd ranks, starting with one, three and five.

At \(k=7\), a support uses at most twelve of the 64 points of \(P_7\).
Signed row permutations act on these points with effective group
order \(2^6 7!\). Starting with one point, adjoin a point in each
possible position. To choose a parent unambiguously, root a child at a
point extremizing its distance-shell signature, bring that point to the
all-positive column, and minimize the encoding over all tied roots and
compatible coordinate permutations. All roots attaining the minimum
are equivalent under the child's stabilizer, so deleting any winning
root gives the same parent orbit. A parent retains a child precisely
when its newly added point is such a root and emits each resulting
canonical child once. Induction on support size proves exhaustion and
uniqueness. The number of transformations carrying a support to its
canonical image gives its stabilizer order, hence its labelled orbit
size. Both the Burnside orbit counts and the sums of orbit sizes
\(\binom{64}{s}\) were checked, including the rank-deficient supports.

Two local calculations gave the same joint distribution of
\((m(F),\beta(F))\) at each support size. One uses the lattice of flats
of \(P_7\). With \(u(W)=\mu(W,P_7)\), the indicator that \(A\) spans
is \(\sum_{W\supseteq A}u(W)\). Summing this indicator over
seven-element subsets of \(F\) counts bases. Summing it over all subsets
of \(F\) with sign \((-1)^{|A|}\) gives the signed M\"obius weight. The
second calculation counts ordinary bases and bases containing no
broken circuit using separately generated closure transitions. The two
support traversals share a canonical-augmentation routine. They choose
opposite distance-signature extrema and use different pivot orders.

For comparing complete polynomials in smaller dimensions, the rank-seven
census retains the size of each flat along with its basis count and
M\"obius weight. The two support enumerations agree on all 453
size-marked classes, including the deficient class. Let $M_{j,s}$
denote the sum of $m(F)$ over rank-$j$ flats of size $s$. When $j$ is
one below the top rank, applying \eqref{eq:weisner-share} to the full
set of $N$ normals gives its weight as
$\sum_s (N-s)M_{j,s}/N$. In seven inputs this supplies $b_8(7)$ from
the size-marked rank-seven data. In ten inputs it supplies $b_{11}(10)$
from the rank-ten data. After obtaining all ranks except six, the
alternating sum $\chi_n(1)=0$ gives $b_6(n)$ whenever that rank occurs.
Thus the coefficient comparisons in the first ten dimensions can also be
made without using the general table of rank-six coefficients.

\subsection{From a support to all extensions of its flat}

A support suffices for the weight in \eqref{eq:sign-supports}. The
geometry above the flat also depends on how often each column occurs.
For each support, enumerate all positive multiplicities
\(c_1+\cdots+c_s=d\). In a sum over chains starting at \(X\), the initial
weight of this case is
\begin{equation}\label{eq:flag-normalization}
 \frac{2^d M}{2^7 7!}\frac{d!}{\prod_j c_j!}
 \frac{m(X)}{\beta(X)} .
\end{equation}
Here \(M\) is the number of labelled supports represented. The
multinomial counts placements for fixed multiplicities.
One may also group support orbits when an explicit change to another
row basis, followed by signed coordinate permutations, gives a common
support representative. This bijects the possible multiplicities and
carries every extension and its weight to the corresponding extension.
The orbit masses of these groups add. In twelve coordinates the
86,448,260 spanning orbit--multiplicity cases reduce to 7,786,651
geometric evaluations in the production traversal.

For any flat \(G\), project all points of \(P_d\) to the quotient by
\(\operatorname{span}G\). Points of \(G\) project to zero. Each occupied
projective direction in the quotient yields precisely one cover \(H\),
consisting of all original points over that direction together with \(G\).
Conversely, each cover has one-dimensional image in this quotient.
This observation gives a direct way to visit all covers and to obtain
the size of each from its fiber. Apply it successively to a chain
\(X\lessdot Y\lessdot Z\lessdot W\lessdot U\) of ranks seven through
eleven, multiplying by \eqref{eq:weisner-share} at each step.

For the first three steps the distinguished set is chosen as follows.
If a flat contains coloops (points whose deletion drops the rank),
use the coloops as candidates. Otherwise use all its points. In
the presence of coloops, or for a flat of size at most 48, keep the
candidates with lexicographically greatest histograms of projective
Hamming distances to all points of the flat. A fixed order of the
distance shells suffices, and all ties are kept. For a larger flat
without coloops keep all points. Projective Hamming distance is the
smaller of the distances between sign-vector representatives with
either orientation. This makes the choice intrinsic under the signed
permutations used in \eqref{eq:flag-normalization}. A branch whose
numerator in \eqref{eq:weisner-share} vanishes contributes zero.
In particular, when a fiber has several points, every such point lies
in the span of \(G\) and any other point of the fiber. All surviving
coloops then lie inside \(G\), and their presence makes the branch
weight zero. A singleton fiber adds one coloop and preserves the old
ones. These observations implement the coloop test with basis
coordinates.

At the last step use all points of \(U\), so the final factor is
\((|U|-|W|)/|U|\). Delay the division and collect the nonnegative
integers
\begin{equation}\label{eq:terminal-incidence}
 I_{w,u}=
 \sum_{\substack{W\lessdot U,\ |W|=w,\ |U|=u\\
                  \operatorname{rk}W=10,\ \operatorname{rk}U=11}}
 m(W)(u-w).
\end{equation}
The first three steps assemble \(m(W)\) exactly by
\eqref{eq:weisner-share}. Thus \(M_u=\sum_w I_{w,u}/u\) is the total
M\"obius weight of rank-eleven flats of size \(u\), and
\(b_{11}(11)=\sum_u M_u\). Each exterior point belongs to a unique
cover of \(W\), giving the further identity
\begin{equation}\label{eq:incidence-marginal}
 \sum_u I_{w,u}=(N-w)
 \sum_{\substack{\operatorname{rk}W=10\\|W|=w}}m(W).
\end{equation}
It gives a separate check on every row from the previously computed
rank-ten spectrum.

%% file: tex/assurance.tex
\section{Reconstructing the eleven-input result}\label{sec:geometric-checks}

\subsection{Exact geometry and integer reconstruction}

Two uses of finite fields enter the flag computation. The first
implements the geometry of a rational span. If \(A\) is a square sign
matrix of order \(r\), then \(2^{r-1}\mid\det A\), by subtracting its
first row from every other row. Hadamard's inequality gives
\[
 \frac{|\det A|}{2^{r-1}}
 \leq \frac{r^{r/2}}{2^{r-1}}\leq 1458 \qquad(1\leq r\leq12).
\]
Consequently reduction at either prime 1481 or 1483 preserves every
nonzero minor of the twelve-coordinate sign vectors as a nonzero
field element and preserves the ranks of all subsets. Quotient membership
and equality of projective directions are rank tests on the original
vectors. Two vectors outside a fixed rank-\(r\) span have the same
projective image precisely when adjoining both increases rank by one.
This proves that the field calculation visits the rational extensions.
The production traversal used 1483. Its first projection uses
fraction-free elimination on seven rows. The residual coordinates are
eight-row sign minors divided by \(128\), of absolute value at most 32.

Many chains through a fixed rank-seven root \(X\) reach the same
rank-ten flat \(W\). Its terminal fiber sizes can be reused. A candidate
cache entry is indexed by a fingerprint of \(W/X\). Before reusing it,
the worker verifies that all three stored independent rays belong to
the current \(W/X\). Each is drawn from a successive nonzero extension
of the root, so they form a basis. Containment in another
three-dimensional space implies equality. The cache is scoped to the
current root and its multiplicities. Thus a collision of fingerprints
cannot merge two distinct flats.

The second use of finite fields accumulates rational branch weights and
recovers the integer \(I_{w,u}\) of \eqref{eq:terminal-incidence}.
The three arithmetic primes are 1,004,535,809, 754,974,721 and
1,224,736,769. The factor \(2^7 7!\) and every distinguished-set
size are units at these primes. The same holds for the basis count,
since \(\beta(X)\leq\binom{64}{7}=621{,}216{,}192\).
The row totals in
\eqref{eq:incidence-marginal} bound the nonnegative cells. The largest
row total and the product of the three primes are respectively
\[
 \begin{aligned}
 B&=856{,}008{,}011{,}793{,}833{,}988{,}986{,}265{,}600,\\
 P&=928{,}839{,}314{,}949{,}915{,}104{,}237{,}322{,}241 .
 \end{aligned}
\]
Since \(B<P\), the three residues determine every cell uniquely. This
also covers cells with three zero residues.

In the production worker, products of two reduced arithmetic residues
are below \(1{,}224{,}736{,}769^2<2^{61}\). A terminal addition
multiplies such a \emph{reduced} branch weight by the number of exterior
points in fibers of a given size, at most 2,048. The local accumulator
is reduced whenever it reaches \(2^{61}\). Before that reduction the
sum is below \(2^{61}+2048\cdot1{,}224{,}736{,}769<2^{62}\).
Products with the orbit mass first reduce that mass modulo the
arithmetic prime. The multinomial is computed over the integers.
\(12!=479{,}001{,}600<2^{31}\), and every factorial product in its
denominator divides \(12!\) in the twelve-coordinate run. The sum of
8,192 reduced worker residues is below \(2^{44}\).
The final integer reconstruction and exact divisions use arbitrary
precision. These bounds describe the path from weighted cases to one
integer cell.

\subsection{What was checked}

The underlying rank-seven checks compare both the number and the
labelled mass of each support orbit class sorted by \((m,\beta)\).
Two full traversals agree on all recorded nonempty incidence cells at
rank eight (28,716 cells across the checked dimensions), rank nine
(8,895), and rank ten (17,425). They share mathematical identities
and portions of the implementation. At the last rank, the two
geometric routes also reproduce all 144 entries of the ten-input
control, whose rank-eleven flat is the whole ground set.

At eleven inputs, the original exhaustive final traversal produced 8,192
worker records. They cover the full partition of the rank-seven input
catalogue. The result has 24,718 nonzero cells in 165 rows and 269
columns. Every row equals its prescribed total in
\eqref{eq:incidence-marginal}, and every column sum is divisible by its
terminal flat size. There are also controls involving individual
cells. For example a rank-eleven flat in twelve coordinates contains
at most 1,024 projective points, because their restrictions to eleven
pivot coordinates are distinct. At equality the remaining coordinate
is a linear form taking only \(1\) and \(-1\) on the entire sign cube.
On squaring the form and comparing coefficients of the pairwise sign
products, all pairwise products of its coefficients vanish. It equals
one pivot coordinate up to sign. There are therefore
\(2\binom{12}{2}=132\) such flats, each a copy of the ten-input
arrangement. Their predicted column agrees at every rank-ten size.
Primitive integer quotient calculations also reproduce the rows
of sizes 384 and 512.

\input{tex/traversal}
The two main computational assumptions are correct generation of the weighted
root catalogue and correct execution of the quotient enumeration on
that catalogue. Replaying the arithmetic from the saved records and
rerunning the geometric enumeration test these assumptions at
different points. The Lean checks in the finite-field calculation
concern that calculation's stated identities and arithmetic.

\subsection{The final two coefficients and the chamber count}

From the terminal size distribution \(M_u\), the last two coefficients
are
\begin{align}
 b_{11}(11)&=\sum_u M_u
     =312{,}872{,}692{,}635{,}434{,}442{,}205{,}349{,}764,\\
 b_{12}(11)&=\frac{1}{2048}\sum_u(2048-u)M_u
     =302{,}695{,}191{,}529{,}913{,}226{,}931{,}151{,}143 .
\end{align}
The expression for \(b_{12}\) uses \eqref{eq:weisner-share} at the whole
ground set with all \(N=2048\) points distinguished. Equations
\eqref{eq:terminal-incidence} and \eqref{eq:incidence-marginal} give
\[
 b_{11}(11)-b_{12}(11)=\frac{1}{N}\sum_u u M_u
 =\frac{1}{N}\sum_w (N-w)M_{10,w}
 =10{,}177{,}501{,}105{,}521{,}215{,}274{,}198{,}621 .
\]
Thus the rank-ten row totals fix the difference of the top coefficients.
For example, moving 132 units from \(I_{10,11}\) to \(I_{10,12}\) would
preserve positivity, every row sum and every column divisibility.
The inferred \(b_{11}\) would decrease by \(132/11-132/12=1\).
The inferred \(b_{12}\) would also decrease by one, changing the chamber
count by two. The supplement therefore records the cell residues as well
as the marginals. Finally, \(\chi_{11}(1)=0\) determines the unique
missing coefficient as
\(b_6(11)=58{,}681{,}849{,}419{,}469{,}056\) when all other
coefficients have been obtained.

For a nonempty central arrangement the root at one equates the
even-rank and odd-rank sums. Zaslavsky's region theorem gives their
sum as the number of chambers \cite{zaslavsky}. In particular, the
finite calculation needed for the chamber count has the short final
form
\[
 \begin{aligned}
 2(b_1+b_3+b_5+b_7+b_9)
      &=328{,}582{,}599{,}211{,}401{,}594{,}533{,}808,\\
 T(11)&=2(b_1+b_3+b_5+b_7+b_9)+2b_{11}\\
      &=626{,}073{,}967{,}870{,}080{,}286{,}005{,}233{,}336 .
 \end{aligned}
\]
Here all \(b_i\) refer to eleven inputs. This proof of the chamber
count uses the five lower odd ranks and the terminal incidence sum.

%% file: tex/traversal.tex
The exact eleven-input result uses the completed traversal at the
geometric prime 1483. An alternative uncached implementation uses the
geometric prime 1481, a different set of arithmetic primes and a fresh
catalogue partition. It passed the ten-input control and eleven-input
pilot tests. I launched the full comparison on December~9, 2026. A pilot
gave an estimate of about 26,000 core-hours. Only the control and pilots
contribute comparison evidence in this version.

%% file: tex/records.tex
\section{Computation records and reproducibility}
\subsection{Chronology and external comparisons}
I obtained the upper bound $T(10)\le 91{,}540{,}534{,}725{,}661{,}511{,}800{,}768$
on November~30, 2026 UTC (December~1 in Yerevan). On
December~1, I improved the upper bound and calculated a sampling estimate of
$3{,}927{,}457{,}969{,}908{,}925{,}595{,}648$. Gowda publicly released
his exact count at 20:22:11 UTC that day and submitted his preprint at
20:29:33 UTC \cite{gowda}. My first documented exact count came from
a four-field reconstruction on December~2. The log records the
completion of 902 worker groups at 18:59:40 UTC. The result file's
modification time is 18:59:52 UTC (22:59:52 in Yerevan), about
22 hours and 38 minutes after Gowda's release. The supplement gives
the numerical chronology, including the later seven-field calculation.

The seven-field run on December~3 completed 4,686 single-threaded parts
in 781 groups across 53 productive hosts. Scheduler CPU time was 22.49
hours and elapsed time was 12 minutes 12 seconds. This accounting covers
the field enumeration for the two polynomials. Gowda reports 137 CPU
node-hours for a cofactor enumeration that also counts canonical
functions and verifies feasibility certificates. The two timings describe
different outputs.

The original eleven-input final-rank calculation used 7,320.06 worker
core-hours. From grid launch to the verified result, 16 hours 38 minutes
34 seconds elapsed. Peak occupancy was 500 workers on 63 productive
hosts. The logged rank-seven through rank-eleven pilots, controls and
production batches together account for 8,048.98 scheduler core-hours.
The supplement records the accounting window so that a single stage can
be compared with the corresponding stage of a later implementation.

\subsection{Replaying the calculation}
The repository at \url{https://github.com/vardang/threshold-counts} and the
ancillary archive \texttt{threshold-replay.zip} contain the source code,
chronology and instructions for both computations. The compact replay
builds the two coefficient columns separately. It compiles the small-field
enumerator, checks one held-out field per dimension through eight inputs,
and reconstructs the larger field values from the seven-field records.
At $p=269$ a second ten-input program fixes one support element at~1 and
orders the others by absolute representative. Its 590 parts give the same
second moment. A direct labelled-vector recurrence checks both programs
at $p=3,5,7,11,13$.

The Lean proofs establish the last-coordinate and root-weight identities.
Using the C enumerator's seven-field records, Lean checks the sums,
polynomial evaluations and chamber arithmetic. For eleven inputs,
Section~\ref{sec:geometric-checks} gives the geometric enumeration and
the integer reconstruction. The compact replay recovers the terminal table
from three residues per cell. Starting from zero, I also summed all
202,039,743 nonzero contributions in the 8,192 original worker outputs.
All three residues matched the archived table at every terminal cell.
Table~\ref{tab:evidence} lists the inputs for each stage. The worker
outputs occupy a separate volume and can be regenerated with the
supplied sources and catalogue instructions.

\begin{table}[htbp]\centering\small
\caption{Reproduction steps for the threshold polynomials.}\label{tab:evidence}
\begin{tabular}{@{}>{\raggedright\arraybackslash}p{.23\linewidth}>{\raggedright\arraybackslash}p{.31\linewidth}>{\raggedright\arraybackslash}p{.39\linewidth}@{}}
\toprule
Input & Operation & Recorded result\\
\midrule
Cube dimension and small primes & Enumerate subset sums for $n=1,\ldots,8$
 & 44 field values, including eight held out from interpolation\\[2pt]
4,686 seven-field records & Sum weighted moments and interpolate over $\mathbb Q$
 & Two polynomials, for $n=9$ and $n=10$\\[2pt]
Weighted rank-seven catalogue & Enumerate quotient covers at 1483
 & Completed eleven-input computation, 8,192 worker outputs\\[2pt]
Original 1483 worker outputs & Sum residues and reconstruct integer cells
 & All 24,718 nonzero cells agree with the compact table\\[2pt]
Alternative catalogue partition & Enumerate quotient covers at 1481
 & Ten-input control and eleven-input pilots completed\\
\bottomrule
\end{tabular}
\end{table}

\subsection*{Acknowledgments and disclosures}
I thank Synopsys for providing computing resources. I received no monetary
funding for this work and report no other competing interests. I used OpenAI
Codex in developing and testing computational methods, organizing the
numerical records, and drafting and revising the manuscript. I take
responsibility for the mathematics and the interpretation of the computational
evidence.